\documentclass[12pt,a4paper]{article}
\usepackage[margin=15mm,footskip=8mm]{geometry}
\usepackage{amsmath,amssymb,amsthm}
\usepackage{tikz,float}
\usepackage[hidelinks]{hyperref}

\hypersetup{
  pdftitle={The list packing number is polynomially bounded by the choice number},
  pdfauthor={Xin Zhang}
}
\title{The list packing number is polynomially bounded by the choice number}
\author{Xin Zhang\\
School of Mathematics and Statistics, Xidian University\\
Xi'an 710071, China\\
\texttt{xzhang@xidian.edu.cn}}
\date{}
\newtheorem{theorem}{Theorem}
\newtheorem{conjecture}[theorem]{Conjecture}
\newtheorem{lemma}[theorem]{Lemma}
\newtheorem{claim}{Claim}[theorem]
\newcommand{\ch}{\chi_\ell}
\newcommand{\pack}{\chi_\ell^\star}
\newcommand{\e}{\mathrm e}
\begin{document}
\setlength{\abovedisplayskip}{7pt plus 2pt minus 2pt}
\setlength{\belowdisplayskip}{7pt plus 2pt minus 2pt}
\maketitle

\begin{abstract}
A list packing of a graph $G$ from lists of size $q$
consists of $q$ proper list colorings in which each vertex
receives each color on its list exactly once.
Cambie, Cames van Batenburg, Davies, and Kang conjectured
that the list packing number of a graph is bounded by
a constant multiple of its choice number.
We improve the previously known exponential upper bound
in terms of the choice number to a polynomial bound.
More precisely, if $G$ has choice number $k$, then every
$q$-list assignment of $G$ admits a packing whenever
$q\ge\max\{k,21\}^{33}$.
We make no attempt to optimize the exponent.
\end{abstract}



\section{Introduction}\label{sec:intro}
Let $G$ be a finite simple graph and let $q$ be a positive integer.
An assignment $L$ of a list $L(v)$ of $q$ distinct colors
to each vertex $v$ of $G$ is called a
\emph{$q$-list assignment}.
A \emph{proper list coloring} assigns to each vertex $v$ a color
from $L(v)$ so that adjacent vertices receive different colors.
A \emph{list packing} consists of $q$ proper list colorings in which
each vertex $v$ receives each color in $L(v)$ exactly once.
Equivalently, a packing is an array with one row for each vertex
and $q$ columns. Each row is a permutation of the corresponding
list, and each column is a proper coloring of $G$.
A graph $G$ is \emph{$q$-choosable} if every $q$-list assignment
of $G$ admits a proper list coloring.
The \emph{choice number} $\ch(G)$ of $G$, also called its
\emph{list chromatic number}, is the least such $q$.
The \emph{list packing number} $\pack(G)$ of $G$ is the least $q$
for which every $q$-list assignment of $G$ admits a packing.

In 1996, Alon, Fellows, and Hare~\cite{afh} suggested studying
a list analogue of the strong chromatic number.
More than two decades later, Cambie, Cames van Batenburg, Davies,
and Kang~\cite{packing} took up this suggestion and initiated
the systematic study of the list packing number.
A single column of a packing is a proper list coloring, so
$\ch(G)\le\pack(G)$.
How much larger must the lists be to guarantee a packing
instead of a single proper list coloring?
Cambie, Cames van Batenburg, Davies, and Kang~\cite{packing}
conjectured that increasing the list size by a constant factor
suffices.

\begin{conjecture}\label{conj:packing}
There is a constant $C$ such that $\pack(G)\le C\ch(G)$ for every graph $G$.
\end{conjecture}
For the four-cycle $C_4$, we have $\ch(C_4)=2$ and
$\pack(C_4)=3$~\cite{packing,bounded}. Thus $C$ must be at least
$3/2$. Cambie~\cite{problems} asked whether $C=2$ suffices.

Cambie, Cames van Batenburg, Davies, and Kang~\cite{packing}
also asked whether $\pack(G)/\ch(G)$ tends to one as $\ch(G)$
tends to infinity. In a subsequent paper~\cite{bounded}, they
asked whether $\pack(G)$ and $\ch(G)$ can differ by more than one.
In a recent preprint, Le~\cite{le} answered both questions by
constructing complete multipartite graphs of arbitrarily large
choice number satisfying
\[
  \pack(G)\ge \frac{13}{12}\ch(G).
\]
Thus the ratio $\pack(G)/\ch(G)$ need not tend to one.
Moreover, the difference $\pack(G)-\ch(G)$ is at least
$\ch(G)/12$ for these graphs and hence can be arbitrarily large.

Cambie, Cames van Batenburg, Davies, and Kang~\cite{packing}
proved that every graph $G$ on $n\ge1$ vertices satisfies
$\pack(G)\le n$. Mudrock~\cite{mudrock} gave a short proof
of this bound using list edge coloring.
Cambie, Cames van Batenburg, Davies, and Kang~\cite{packing}
also proved that for every graph $G$ on $n$ vertices with
at least one edge,
\[
  \pack(G)=O(\chi_f(G)\log n),
\]
where $\chi_f(G)$ is the fractional chromatic number of $G$.
Since $\chi_f(G)\le\chi(G)$, where $\chi(G)$ is the chromatic
number of $G$, this implies $\pack(G)=O(\chi(G)\log n)$.
Das, Sankarnarayanan, and Wu~\cite{dsw} gave a short direct
proof of this latter bound using Hall's theorem.
As $\chi(G)\le\ch(G)$, we obtain
\[
  \pack(G)=O(\ch(G)\log n).
\]

For graphs of maximum degree $\Delta\ge4$, Cambie,
Cames van Batenburg, Davies, and Kang~\cite{bounded}
proved that $\pack(G)\le 2\Delta-2$.
However, neither $n$ nor $\Delta$ can be bounded in terms
of the choice number alone. For instance, the star $K_{1,m}$
has choice number two, $m+1$ vertices and maximum degree $m$.

Another approach is to bound the list packing number in terms
of the sparsity of the graph. Cambie, Cames van Batenburg,
and Zhu~\cite{forests} proved that $\pack(G)\le 2^r$
whenever the edge set of $G$ can be covered by $r$ forests.
In particular, they obtained $\pack(G)\le4$ for every
triangle-free planar graph.

A bound in terms of the choice number alone follows from
a result on degeneracy. Let $G$ be a graph with at least
one edge and let $k=\ch(G)$. The \emph{degeneracy} $d$ of $G$
is the largest minimum degree of a nonempty subgraph of $G$.
Cambie, Cames van Batenburg, Davies, and Kang~\cite{packing}
proved that
\begin{equation}\label{eq:degeneracy-bound}
  \pack(G)\le 2d.
\end{equation}
They also observed that, together with Alon's lower bound
on the choice number in terms of the minimum degree~\cite{alon},
this gives $\pack(G)\le 2^{O(k)}$.

We can make this exponential bound more precise using
a result of Saxton and Thomason~\cite{st}. They proved that
every graph of average degree $D$ has choice number at least
$(1-o(1))\log_2 D$ as $D\to\infty$.
Let $H$ be a subgraph of $G$ with minimum degree $d$,
and let $D$ be the average degree of $H$.
Since $D\ge d$ and $\ch(H)\le\ch(G)$, we have
\[
  k\ge\ch(H)\ge(1-o(1))\log_2 D
    \ge(1-o(1))\log_2 d
  \qquad\text{as } d\to\infty.
\]
By~\eqref{eq:degeneracy-bound}, $k\le\pack(G)\le2d$,
so $d\to\infty$ as $k\to\infty$.
It follows that $\log_2 d\le(1+o(1))k$ and hence
\[
  \pack(G)\le 2d\le 2^{(1+o(1))k}
  \qquad\text{as } k\to\infty.
\]

The complete bipartite graphs $K_{m,m}$ illustrate the
limitations of both the degeneracy bound and the forest
covering bound. The degeneracy of $K_{m,m}$ is $m$.
On the other hand, the bound of Cambie, Cames van Batenburg,
Davies, and Kang~\cite{packing} for bipartite graphs gives
\[
  \ch(K_{m,m})\le\pack(K_{m,m})
    \le(1+o(1))\log_2(2m).
\]
Since $K_{m,m}$ has average degree $m$, the result of Saxton
and Thomason~\cite{st} gives
\[
  \ch(K_{m,m})\ge(1-o(1))\log_2 m.
\]
Consequently,
\[
  \ch(K_{m,m})\sim\pack(K_{m,m})\sim\log_2 m
  \qquad\text{as } m\to\infty.
\]
Thus~\eqref{eq:degeneracy-bound} gives the upper bound $2m$, which is exponential
in the choice number. Furthermore, each forest on $2m$ vertices
has at most $2m-1$ edges. Covering the $m^2$ edges of $K_{m,m}$
therefore requires at least $m^2/(2m-1)$ forests.
Neither bound yields a polynomial upper bound on $\pack(G)$
in terms of $\ch(G)$ alone.

In this paper, we replace the exponential upper bound by
a polynomial one, taking a step toward
Conjecture~\ref{conj:packing}.

\begin{theorem}\label{thm:main}
Let $G$ be a graph with choice number $k$.
For every integer $q\ge\max\{k,21\}^{33}$, every
$q$-list assignment of $G$ admits a packing.
In particular,
\[
  \pack(G)\le\max\{k,21\}^{33}.
\]
\end{theorem}

Theorem~\ref{thm:main} gives $\pack(G)=O(\ch(G)^{33})$
for all graphs $G$.

A natural approach to constructing a packing is to fill
the array one column at a time. For a $k$-choosable graph
with lists of size $q\ge k$, we can fill the first $q-k+1$
columns in this way, since each vertex has at least $k$
unused colors at every step. The remaining $k-1$ colors
at each vertex, however, need not admit a proper list coloring.

Our main idea is to reserve some colors at each vertex
and construct the earlier columns so that selected entries
can later be moved to the last $k-1$ columns. We insert
reserved colors into the vacated positions while keeping
all columns proper.

In Section~\ref{sec:sublists}, we partition the edges to reduce
the construction of disjoint sublists to a problem on a bipartite
graph of bounded maximum degree. We partition one side of this
graph and select colors from the lists on the other side to form
disjoint sublists. These sublists let us reserve positions where
a color can be inserted without conflicting with a neighbor.
We use this observation to prove an exchange lemma and apply
it twice in Section~\ref{sec:main}.

\section{Disjoint sublists and exchanges}\label{sec:sublists}

\subsection{An edge partition}

We first prove an edge partition lemma that will allow us
to reduce the construction of disjoint sublists to the case
of bounded maximum degree.

\begin{lemma}\label{lem:degree}
Let $k\ge21$ be an integer. Let $F$ be a $k$-choosable graph. We can partition
$E(F)$ into two sets $E_1$ and $E_2$, either of which may be empty,
with the following properties.
\begin{enumerate}
\renewcommand{\labelenumi}{(\roman{enumi})}
\renewcommand{\theenumi}{\roman{enumi}}
\item\label{item:incident} Each vertex is incident with at most $2^{k^2}$ edges in $E_1$.
\item\label{item:endpoint} We can choose one endpoint of each edge in $E_2$
so that no vertex is chosen more than $k-1$ times.
\end{enumerate}
\end{lemma}

\begin{proof}
Put
\begin{equation}\label{eq:edge-parameters}
  D=2^{k^2},\qquad L=k^{k+1}.
\end{equation}
We will construct the desired partition by removing vertices
one at a time. We first establish two claims that will allow
us to choose a suitable vertex at each step.

Fix a nonempty subgraph $F'$ of $F$. For each
$W\subseteq V(F')$, let
\begin{equation}\label{eq:counted}
  T(W)=\{v\in V(F')\setminus W:
          |N_{F'}(v)\cap W|\ge k\},
\end{equation}
where $N_{F'}(v)$ denotes the set of neighbors of $v$ in $F'$.

\begin{claim}\label{clm:neighbor-count}
For every $W\subseteq V(F')$, we have
\begin{equation}\label{eq:many}
  |T(W)|\le L|W|.
\end{equation}
\end{claim}

\begin{proof}
Fix $W\subseteq V(F')$ and put $b=|T(W)|$.
Give each vertex $w\in W$ a list $C(w)$ of $k$ colors,
with all these lists pairwise disjoint.
For each $v\in T(W)$, choose a set $S_v$ of exactly $k$
neighbors of $v$ in $W$.

At each $v\in T(W)$, we form a \emph{candidate list} by
choosing one color from each of the lists $C(w)$ with
$w\in S_v$. Since these lists are pairwise disjoint, each
choice gives a set of $k$ distinct colors, and different
choices give different sets. Thus there are $k^k$ candidate
lists at each $v\in T(W)$. Choosing one candidate list
at each vertex of $T(W)$ gives $(k^k)^b$ list assignments
on $T(W)$.

Fix a coloring $\varphi$ of $W$ from the lists $C(w)$.
For each $v\in T(W)$, the candidate list $\{\varphi(w):w\in S_v\}$
leaves no available color at $v$, since every color on this list
is used by a neighbor of $v$.
Consequently, at most $k^k-1$ candidate lists at $v$
contain a color not used by $\varphi$ on $S_v$.
It follows that $\varphi$ can extend to a proper coloring
for at most $(k^k-1)^b$ of the list assignments on $T(W)$.

Let $\mathcal A$ be the set of all assignments of candidate
lists to the vertices of $T(W)$. For each coloring $\varphi$
of $W$ from the lists $C(w)$, let $\mathcal A_\varphi$
consist of the assignments in $\mathcal A$ for which
$\varphi$ extends to a proper list coloring of
$F'[W\cup T(W)]$. By the preceding argument,
\begin{equation}\label{eq:extension-count}
  |\mathcal A_\varphi|\le (k^k-1)^b.
\end{equation}

We now show that the sets $\mathcal A_\varphi$ cover
$\mathcal A$. Fix any assignment in $\mathcal A$.
Together with the fixed lists on $W$, it gives a list
of size $k$ at every vertex of $F'[W\cup T(W)]$.
Assign arbitrary lists of size $k$ to the remaining vertices
of $F$. Since $F$ is $k$-choosable, it admits a proper
coloring from these lists. Let $\varphi$ be the restriction
of this coloring to $W$. Then the chosen assignment belongs
to $\mathcal A_\varphi$. Thus
\[
  \mathcal A=\bigcup_\varphi\mathcal A_\varphi.
\]

Since the lists on $W$ are pairwise disjoint, all $k^{|W|}$
choices of colors on $W$ are proper. An assignment may belong
to more than one set $\mathcal A_\varphi$, so
\[
  (k^k)^b
  =|\mathcal A|
  =\left|\bigcup_\varphi\mathcal A_\varphi\right|
  \le\sum_\varphi|\mathcal A_\varphi|
  \overset{\eqref{eq:extension-count}}{\le} k^{|W|}(k^k-1)^b.
\]
Dividing by $(k^k)^b$ and using $1-x\le\e^{-x}$ with
$x=1/k^k$, we obtain
\[
  1\le k^{|W|}\left(1-\frac{1}{k^k}\right)^b
    \le k^{|W|}\e^{-b/k^k}.
\]
Taking natural logarithms gives
\[
  0\le |W|\ln k-\frac{b}{k^k}.
\]
Since $\ln k\le k$, it follows that
\[
  b\le k^k|W|\ln k\le k^{k+1}|W|\overset{\eqref{eq:edge-parameters}}{=}L|W|,
\]
as required.
\end{proof}

\begin{claim}\label{clm:removable}
The graph $F'$ contains a vertex of degree at most $D$
with at most $k-1$ neighbors of degree greater than $D$,
where all degrees are taken in $F'$.
\end{claim}

\begin{proof}
Let $n=|V(F')|$ and put
\begin{equation}\label{eq:high-degree}
  U=\{u\in V(F'):d_{F'}(u)>D\}.
\end{equation}
By~\eqref{eq:counted}, every vertex outside $U\cup T(U)$
has the required properties. Since
$|T(U)|\le L|U|$ by Claim~\ref{clm:neighbor-count},
it suffices to prove that
\begin{equation}\label{eq:room}
  (L+1)|U|<n.
\end{equation}

To bound $|U|$, we apply Claim~\ref{clm:neighbor-count}
to a random set $W\subseteq V(F')$.
Include each vertex of $F'$ in $W$ independently with
probability
\begin{equation}\label{eq:sampling-probability}
  \rho=\frac{1}{4L^2}.
\end{equation}
We will show that every vertex of $U$ belongs to $T(W)$
with probability at least $1/2$.

Fix $u\in U$. Since $L=k^{k+1}$ by~\eqref{eq:edge-parameters} and $k\ge21$, we have
\begin{equation}\label{eq:degree-size}
  4k^2L^2
  =2^{2+(2k+4)\log_2 k}
  \le 2^{2+k^2/2+k}
  \le 2^{k^2}=D.
\end{equation}
Here we used $\log_2 k\le k/4$ and $k+2\le k^2/2$.
The first inequality follows since $(\log_2 x)/x$ is
decreasing for $x\ge21$ and $\log_2 21<5<21/4$.

By~\eqref{eq:high-degree} and~\eqref{eq:degree-size},
$d_{F'}(u)>D\ge 4k^2L^2$. Thus
we can choose $k$ pairwise disjoint subsets of $N_{F'}(u)$,
each of size $4kL^2$.
Fix these sets before sampling $W$.
By independence, the probability that any particular one
of these sets is disjoint from $W$ is
\[
  (1-\rho)^{4kL^2}
  \le\e^{-4kL^2\rho}
  \overset{\eqref{eq:sampling-probability}}{=}\e^{-k}.
\]
If $u\notin W$ and each of the $k$ sets meets $W$,
then $u$ has at least $k$ distinct neighbors in $W$
and hence belongs to $T(W)$.
The union bound therefore gives
\[
  \Pr(u\notin T(W))
  \le \rho+k\e^{-k}
  <\frac12,
\]
where the last inequality follows from $\rho\le1/4$ and
$k\e^{-k}\le2/k<1/4$, since $\e^k\ge k^2/2$.

By linearity of expectation,
\[
  \mathbb E|T(W)|
  =\sum_{v\in V(F')}\Pr(v\in T(W))
  \ge\sum_{u\in U}\Pr(u\in T(W))
  \ge\frac{|U|}{2}.
\]
On the other hand,~\eqref{eq:many} holds for every
realization of $W$. Since $\mathbb E|W|=n\rho$, we obtain
\[
  \frac{|U|}{2}
  \le\mathbb E|T(W)|
  \le L\mathbb E|W|
  =Ln\rho
  \overset{\eqref{eq:sampling-probability}}{=}\frac{n}{4L}.
\]
Thus $|U|\le n/(2L)$. As $L>1$, it follows that
\[
  (L+1)|U|\le\frac{L+1}{2L}n<n,
\]
which proves~\eqref{eq:room}.
\end{proof}

We now construct the partition. Initially, let $F'=F$
and $E_1=E_2=\emptyset$.
Whenever $F'$ is nonempty, choose a vertex $w$ as in
Claim~\ref{clm:removable}.
For each edge $wv$ of $F'$ with $d_{F'}(v)>D$,
put $wv$ in $E_2$ and choose $w$ as its endpoint.
Put all other edges of $F'$ incident with $w$ in $E_1$.
Delete $w$ from $F'$ and repeat.
Since the two claims hold for every nonempty subgraph of $F$,
the procedure continues until all vertices have been removed.

Each edge of $F$ is assigned to exactly one of $E_1$ and $E_2$
when its first endpoint is removed.
A vertex can be chosen as an endpoint of an edge in $E_2$
only when it is removed. At that step it has at most $k-1$
neighbors of degree greater than $D$ in the remaining graph.
This proves~(\ref{item:endpoint}).

Finally, fix a vertex $v\in V(F)$.
While the degree of $v$ in the remaining graph exceeds $D$,
the vertex $v$ cannot be removed, and every edge it loses
is assigned to $E_2$.
Thus, at the first step at which the degree of $v$ is at most
$D$, no edge incident with $v$ has yet been assigned to $E_1$.
At most $D$ edges incident with $v$ remain at this step,
so at most $D$ such edges can belong to $E_1$.
This proves~(\ref{item:incident}).
\end{proof}

\subsection{Selecting sublists in bipartite graphs}

We use the following form of the asymmetric Lov\'asz
local lemma, as given by Alon and Spencer~\cite[Lemma~5.1.1]{as}.

\begin{lemma}\label{lem:local}
Let $(A_\alpha)_{\alpha\in\mathcal I}$ be a finite family
of events, and let $H$ be a graph on $\mathcal I$.
For each $\alpha\in\mathcal I$, let $\Gamma(\alpha)$ denote
the set of neighbors of $\alpha$ in $H$.
Suppose that each $A_\alpha$ is independent of every event
determined by the events $A_\beta$ with
$\beta\in\mathcal I\setminus(\{\alpha\}\cup\Gamma(\alpha))$.
If there exist real numbers $x_\alpha\in[0,1)$,
$\alpha\in\mathcal I$, such that
\begin{equation}\label{eq:local}
  \Pr(A_\alpha)\le x_\alpha
  \prod_{\beta\in\Gamma(\alpha)}(1-x_\beta)
  \qquad(\alpha\in\mathcal I),
\end{equation}
then
\[
  \Pr\left(\bigcap_{\alpha\in\mathcal I}
  \overline{A_\alpha}\right)>0.
\]
\end{lemma}

For the next two lemmas, let $k\ge21$ be an integer.
Let $H$ be a bipartite graph with parts $X$ and $Y$ satisfying
\begin{equation}\label{eq:degree}
  \Delta(H)\le D,\qquad D=2^{k^2}.
\end{equation}
Put
\begin{equation}\label{eq:list-sizes}
  P=k^5,\qquad h=k^3.
\end{equation}
Each $u\in X$ has a specified color $c(u)$, and each
$v\in Y$ has a list $C(v)$ of $P$ colors.

For $Z\subseteq X$, consider choosing $h$ colors from
each $C(v)$ while avoiding the colors specified at the
neighbors of $v$ in $Z$. The available colors at $v\in Y$
form the set
\begin{equation}\label{eq:available-colors}
  C_Z(v)=C(v)\setminus
  \{c(u):u\in N_H(v)\cap Z\}.
\end{equation}
Let $B(Z)$ consist of the vertices at which such a choice
is impossible. Thus
\begin{equation}\label{eq:exception}
  B(Z)=\{v\in Y:|C_Z(v)|<h\}.
\end{equation}

\begin{lemma}\label{lem:partition}
Suppose in addition that $H$ is $k$-choosable.
There is a partition $X=X_1\cup\cdots\cup X_k$,
with empty parts permitted, such that for every
$i\in\{1,\ldots,k\}$ and every $Z\subseteq X_i$, we have
\begin{equation}\label{eq:parts}
  |B(Z)|\le k^4|Z|.
\end{equation}
\end{lemma}

\begin{proof}
Call a set $Z\subseteq X$ \emph{bad} if
\begin{equation}\label{eq:bad-set}
  |B(Z)|>k^4|Z|.
\end{equation}
Since $C_{\varnothing}(v)=C(v)$ has size $P\ge h$ for
every $v\in Y$, we have $B(\varnothing)=\varnothing$.
Thus every bad set is nonempty.
Our goal is to partition $X$ into $k$ sets, none of which
contains a bad set.

Let $J$ be the graph on $X$ in which two distinct vertices
are adjacent if they have a common neighbor in $H$.
We say that a nonempty set $Z\subseteq X$ is
\emph{connected} if $J[Z]$ is connected.

\begin{claim}\label{clm:connected-bad}
Every bad set contains a connected bad set.
\end{claim}

\begin{proof}
Let $Z$ be a bad set and let $W_1,\ldots,W_r$ be the
vertex sets of the connected components of $J[Z]$.
For $W\subseteq X$, write
\[
  N_H(W)=\bigcup_{u\in W}N_H(u).
\]
The sets $N_H(W_1),\ldots,N_H(W_r)$ are pairwise disjoint.
Indeed, if some $v\in Y$ had neighbors in two distinct
components of $J[Z]$, these neighbors would be adjacent
in $J$, a contradiction.

We show that
\begin{equation}\label{eq:component-exception}
  B(W_a)=B(Z)\cap N_H(W_a)
  \qquad (1\le a\le r).
\end{equation}
First, we show that
\begin{equation}\label{eq:exception-neighbors}
  B(W)\subseteq N_H(W)\qquad(W\subseteq X).
\end{equation}
Indeed, if $v\in B(W)$, then
$|C_W(v)|<h\le P=|C(v)|$ by~\eqref{eq:exception}.
Thus~\eqref{eq:available-colors} implies
$N_H(v)\cap W\ne\varnothing$, so $v\in N_H(W)$.
Now fix $a\in\{1,\ldots,r\}$.
For every $v\in N_H(W_a)$, the disjointness of the
neighborhoods gives
\[
  N_H(v)\cap Z=N_H(v)\cap W_a.
\]
Hence $C_Z(v)=C_{W_a}(v)$ by~\eqref{eq:available-colors}.
By~\eqref{eq:exception}, $v\in B(Z)$ if and only if
$v\in B(W_a)$. This proves~\eqref{eq:component-exception}.

Since $B(Z)\subseteq N_H(Z)$ by~\eqref{eq:exception-neighbors}, we obtain
\[
  B(Z)
  =B(Z)\cap N_H(Z)
  =B(Z)\cap\bigcup_{a=1}^r N_H(W_a)
  =\bigcup_{a=1}^r\bigl(B(Z)\cap N_H(W_a)\bigr)
  \overset{\eqref{eq:component-exception}}{=}
  \bigcup_{a=1}^r B(W_a).
\]
This union is disjoint because the sets $N_H(W_a)$
are pairwise disjoint.
If none of the sets $W_a$ were bad, we would have
\[
  |B(Z)|
  =\sum_{a=1}^r |B(W_a)|
  \le k^4\sum_{a=1}^r |W_a|
  =k^4|Z|,
\]
contrary to the assumption that $Z$ is bad.
\end{proof}

We will construct a $k$-list assignment of $H$ whose colors
are ordered pairs. Give each $u\in X$ the list
\begin{equation}\label{eq:paired-list}
  \{(c(u),i):1\le i\le k\}.
\end{equation}
Whatever $k$-element lists we assign to the vertices of $Y$,
the $k$-choosability of $H$ guarantees a proper list coloring
$f$. Such a coloring determines a partition of $X$ into
the sets
\begin{equation}\label{eq:color-parts}
  X_i=\{u\in X:f(u)=(c(u),i)\}
  \qquad(1\le i\le k).
\end{equation}

By Claim~\ref{clm:connected-bad}, this partition
satisfies~\eqref{eq:parts} if no $X_i$ contains a connected
bad set. To ensure this, we will choose the lists on $Y$
so that, for every connected bad set $Z$ and every
$i\in\{1,\ldots,k\}$, some vertex $v\in Y$ has a list
consisting entirely of colors of the form $(c(u),i)$
with $u\in N_H(v)\cap Z$.
If $Z\subseteq X_i$, then every color on the list at $v$
would be used by a neighbor of $v$ in $Z$, contradicting
the properness of $f$.

For each $v\in Y$, fix a partition of $C(v)$ into
$P/k=k^4$ groups of $k$ colors each.
Choose one of these groups $T_v$ uniformly at random
and, independently, choose an index $j_v$ uniformly from
$\{1,\ldots,k\}$. Give $v$ the list
\begin{equation}\label{eq:random-list}
  \{(a,j_v):a\in T_v\}.
\end{equation}
Make the choices at distinct vertices of $Y$ independently.

Fix $Z\subseteq X$ and $i\in\{1,\ldots,k\}$.
Suppose that every $u\in Z$ receives the color $(c(u),i)$.
We say that $Z$ \emph{blocks} the list at $v\in Y$
for index $i$ if every color on that list is used by
a neighbor of $v$ in $Z$.
In this case, the coloring of $Z$ cannot be extended to $v$.

If $j_v\ne i$, no color on the list at $v$ is used by
a vertex of $Z$. If $j_v=i$, a color $(a,i)$ on the list
at $v$ is available precisely when no neighbor $u$ of $v$
in $Z$ satisfies $c(u)=a$. By~\eqref{eq:available-colors},
this is equivalent to $a\in C_Z(v)$.
It follows from~\eqref{eq:random-list} that $Z$ blocks
the list at $v$ for index $i$ if and only if
\begin{equation}\label{eq:block}
  j_v=i
  \quad\text{and}\quad
  T_v\cap C_Z(v)=\varnothing.
\end{equation}

For each connected bad set $Z$ and each $i\in\{1,\ldots,k\}$,
let $A_{Z,i}$ be the event that $Z$ blocks none of the lists
at the vertices of $B(Z)$ for index $i$.
We will use Lemma~\ref{lem:local} to show that, with positive
probability, none of these events occurs.

Fix a connected bad set $Z$ and an index $i$, and put $s=|Z|$.
For each $v\in B(Z)$, the set $C_Z(v)$ is fixed before
the random choices are made, and
$|C_Z(v)|<h=k^3$ by~\eqref{eq:exception}.
Since each color of $C_Z(v)$ belongs to exactly one of the
$k^4$ groups at $v$, at most $|C_Z(v)|$ groups meet $C_Z(v)$.
Consequently,
\[
  \Pr(T_v\cap C_Z(v)\ne\varnothing)
  \le\frac{|C_Z(v)|}{k^4}
  <\frac1k.
\]
The choices of $T_v$ and $j_v$ are independent. Hence,
by~\eqref{eq:block}, the probability that $Z$ blocks
the list at $v$ for index $i$ is
\begin{equation}\label{eq:blocking-probability}
  \Pr(j_v=i)\Pr(T_v\cap C_Z(v)=\varnothing)
  \ge\frac1k\left(1-\frac1k\right)
  \ge\frac1{2k}.
\end{equation}

For fixed $Z$ and $i$, whether $Z$ blocks the list at $v$
depends only on the choices of $T_v$ and $j_v$.
These choices are independent at distinct vertices of $Y$.
Since $Z$ is bad, $|B(Z)|>k^4s$ by~\eqref{eq:bad-set}.
Using~\eqref{eq:blocking-probability} and $1-x\le\e^{-x}$, we obtain
\begin{equation}\label{eq:failure}
  \Pr(A_{Z,i})
  \le\left(1-\frac1{2k}\right)^{|B(Z)|}
  \le\e^{-|B(Z)|/(2k)}
  \le\e^{-k^3s/2}
  \le D^{-6s}.
\end{equation}
For the last inequality, note that $\ln D=k^2\ln 2$
by~\eqref{eq:degree} and that $k/2\ge6\ln 2$ for $k\ge21$.

We next construct a dependency graph for the events $A_{Z,i}$.
Its vertex set is
\[
  \Lambda=\{(Z,i):Z\subseteq X\text{ is a connected bad set},
  \ 1\le i\le k\}.
\]
Two distinct vertices $(Z,i)$ and $(Z',j)$ are adjacent
if and only if $N_H(Z)\cap N_H(Z')\ne\varnothing$.
Let $\Gamma(Z,i)$ denote the set of neighbors of $(Z,i)$
in this graph.

If $(Z',j)$ is distinct from and nonadjacent to $(Z,i)$,
then $N_H(Z)\cap N_H(Z')=\varnothing$ by the definition
of the dependency graph. Hence~\eqref{eq:exception-neighbors}
gives
\[
  B(Z)\cap B(Z')
  \subseteq N_H(Z)\cap N_H(Z')
  =\varnothing.
\]
The event $A_{Z,i}$ depends only on the random choices at
vertices of $B(Z)$, whereas all events indexed by pairs
outside $\{(Z,i)\}\cup\Gamma(Z,i)$ are determined by the
random choices at vertices of $Y\setminus B(Z)$.
The independence of these two collections of random choices
gives the independence required in Lemma~\ref{lem:local}.

For each pair $(Z,i)$ indexing an event, put
\begin{equation}\label{eq:local-weight}
  x_{Z,i}=D^{-5|Z|}.
\end{equation}
Since every bad set is nonempty and $D>1$, we have
$0<x_{Z,i}<1$.

To estimate the product in~\eqref{eq:local}, we first
bound the total weight of the events associated with
a single vertex of $X$.
For $u\in X$, let $N_J[u]=\{u\}\cup N_J(u)$ and put
\begin{equation}\label{eq:local-pairs}
  \mathcal I(u)=
  \{(Z',j)\in\Lambda:Z'\cap N_J[u]\ne\varnothing\}.
\end{equation}

\begin{claim}\label{clm:local-weight}
For every $u\in X$, we have
\[
  \sum_{(Z',j)\in\mathcal I(u)}x_{Z',j}<\frac12.
\]
\end{claim}

\begin{proof}
Fix $u\in X$. By~\eqref{eq:degree}, the vertex $u$ has
at most $D$ neighbors in $H$, each of which has at most
$D-1$ other neighbors in $X$. Hence
\begin{equation}\label{eq:closed-neighborhood}
  |N_J[u]|\le1+D(D-1)\le D^2.
\end{equation}
The same bound holds for every vertex of $J$.

Fix $w\in X$ and a positive integer $t$.
We first bound the number of connected sets of $t$ vertices
in $J$ that contain $w$.
For each such set $Z'$, choose a spanning tree of $J[Z']$
and root it at $w$. A depth-first traversal of this tree,
starting and ending at $w$, traverses each tree edge twice.
It therefore gives a walk of length $2(t-1)$ in $J$
whose set of visited vertices is exactly $Z'$.
Distinct sets give distinct walks, since the set of visited
vertices determines $Z'$.

By~\eqref{eq:closed-neighborhood}, each step of the walk
has at most $D^2$ choices. Thus
\begin{equation}\label{eq:connected-set-count}
  \bigl|\{Z'\subseteq X:w\in Z',\ |Z'|=t,\ J[Z']\text{ is connected}\}\bigr|
  \le (D^2)^{2(t-1)}=D^{4(t-1)}.
\end{equation}

For a pair $(Z',j)\in\mathcal I(u)$ with $|Z'|=t$,
we may first choose a vertex $w\in Z'\cap N_J[u]$,
then a connected set $Z'$ of size $t$ containing $w$,
and finally an index $j\in\{1,\ldots,k\}$.
There are at most $D^2$ choices for $w$ by~\eqref{eq:closed-neighborhood}
and at most $D^{4(t-1)}$ choices for $Z'$ by~\eqref{eq:connected-set-count}.
Thus there are at most $D^2D^{4(t-1)}k$ such pairs. A pair may be counted more
than once if $Z'$ contains several vertices of $N_J[u]$,
which only increases the upper bound.

Grouping the pairs according to $t=|Z'|$ and
using~\eqref{eq:local-weight}, we obtain
\[
  \sum_{(Z',j)\in\mathcal I(u)}x_{Z',j}
  \le\sum_{t\ge1}D^2D^{4(t-1)}kD^{-5t}
  =\frac{k}{D^2}\sum_{t\ge1}D^{-t}
  =\frac{k}{D^2(D-1)}
  <\frac12,
\]
where the last inequality follows from $D\ge k\ge21$.
\end{proof}

We now verify~\eqref{eq:local}.
Fix a connected bad set $Z$ and an index $i$, and put
$s=|Z|$. We first show that
\begin{equation}\label{eq:dependency-cover}
  \Gamma(Z,i)\subseteq\bigcup_{u\in Z}\mathcal I(u).
\end{equation}
Indeed, fix $(Z',j)\in\Gamma(Z,i)$.
By the definition of the dependency graph, we can choose
a vertex $v\in N_H(Z)\cap N_H(Z')$.
Choose $u\in N_H(v)\cap Z$ and $u'\in N_H(v)\cap Z'$.
If $u\ne u'$, then $u$ and $u'$ are adjacent in $J$
because they have a common neighbor $v$ in $H$.
If $u=u'$, then $u'\in N_J[u]$ by the definition of
the closed neighborhood. In either case,
\[
  u'\in Z'\cap N_J[u].
\]
Hence $(Z',j)\in\mathcal I(u)$ by~\eqref{eq:local-pairs}.
Since $u\in Z$, this proves~\eqref{eq:dependency-cover}.

For any finite family of numbers $y_a\in[0,1]$, we have
\[
  \prod_a(1-y_a)\ge1-\sum_a y_a.
\]
This follows by induction on the number of factors,
using $(1-y)(1-z)\ge1-y-z$ for $y,z\ge0$.
Thus Claim~\ref{clm:local-weight} gives
\begin{equation}\label{eq:local-product}
  \prod_{(Z',j)\in\mathcal I(u)}(1-x_{Z',j})
  \ge1-\sum_{(Z',j)\in\mathcal I(u)}x_{Z',j}
  \ge\frac12
  \qquad (u\in X).
\end{equation}

By~\eqref{eq:dependency-cover}, every pair in $\Gamma(Z,i)$
belongs to $\mathcal I(u)$ for at least one $u\in Z$.
Since $0<1-x_{Z',j}<1$ for every $(Z',j)\in\Lambda$,
including additional factors can only decrease the product.
Moreover, if a pair belongs to several sets $\mathcal I(u)$,
its factor occurs once in the product over their union
but several times in the iterated product. Hence
\[
  \prod_{(Z',j)\in\Gamma(Z,i)}(1-x_{Z',j})
  \ge
  \prod_{(Z',j)\in\bigcup_{u\in Z}\mathcal I(u)}
  (1-x_{Z',j})
  \ge
  \prod_{u\in Z}
  \prod_{(Z',j)\in\mathcal I(u)}(1-x_{Z',j})
  \overset{\eqref{eq:local-product}}{\ge}
  \prod_{u\in Z}\frac12
  =2^{-s},
\]
where $s=|Z|$.
Since $D\ge2$, we have $2^{-s}\ge D^{-s}$.
Combining the preceding product estimate with
\eqref{eq:local-weight} and~\eqref{eq:failure}, we obtain
\[
  x_{Z,i}\prod_{(Z',j)\in\Gamma(Z,i)}(1-x_{Z',j})
  \ge D^{-5s}2^{-s}
  \ge D^{-5s}D^{-s}
  =D^{-6s}
  \ge \Pr(A_{Z,i}).
\]
Thus~\eqref{eq:local} holds for every $(Z,i)\in\Lambda$.

By Lemma~\ref{lem:local}, with positive probability none
of the events $A_{Z,i}$ occurs.
Fix a choice of $T_v$ and $j_v$ for each $v\in Y$ such that
none of the events $A_{Z,i}$ occurs.
The lists in~\eqref{eq:paired-list} on $X$ and
\eqref{eq:random-list} on $Y$ form a $k$-list assignment
of $H$, since $|T_v|=k$ for every $v\in Y$.
By the $k$-choosability of $H$, there exists a proper
coloring $f$ of $H$ from these lists.

Define $X_1,\ldots,X_k$ as in~\eqref{eq:color-parts}.
Since each $u\in X$ receives exactly one color from its
list, the sets $X_1,\ldots,X_k$ form a partition of $X$.

Suppose that some $X_i$ contains a bad set.
By Claim~\ref{clm:connected-bad}, it contains a connected
bad set $Z$. Since $A_{Z,i}$ does not occur, there exists
a vertex $v\in B(Z)$ such that, by~\eqref{eq:block},
\[
  j_v=i
  \quad\text{and}\quad
  T_v\cap C_Z(v)=\varnothing.
\]
Since $T_v\subseteq C(v)$ and $T_v\cap C_Z(v)=\varnothing$,
we have
\[
  T_v
  \subseteq C(v)\setminus C_Z(v)
  \overset{\eqref{eq:available-colors}}{=}
  C(v)\cap\{c(u):u\in N_H(v)\cap Z\}
  \subseteq\{c(u):u\in N_H(v)\cap Z\}.
\]
By~\eqref{eq:random-list}, we have $f(v)=(a,i)$ for
some $a\in T_v$. Thus there exists a vertex
$u\in N_H(v)\cap Z$ with $c(u)=a$.
Since $u\in Z\subseteq X_i$, we obtain
\[
  f(u)\overset{\eqref{eq:color-parts}}{=}
  (c(u),i)=(a,i)=f(v),
\]
contradicting the properness of $f$.
Thus no $X_i$ contains a bad set, proving~\eqref{eq:parts}.
\end{proof}

We next show how the bound on $|B(Z)|$ in~\eqref{eq:parts}
can be used to choose sublists of size $h$.

\begin{lemma}\label{lem:selection}
Let $U\subseteq X$ satisfy
\begin{equation}\label{eq:exception-bound}
  |B(Z)|\le k^4|Z|
  \qquad\text{for every }Z\subseteq U.
\end{equation}
Then we can choose a sublist $S(v)\subseteq C(v)$ of size
$h=k^3$ for each $v\in Y$ so that
\begin{equation}\label{eq:selection}
  \bigl|\{v\in N_H(u):c(u)\in S(v)\}\bigr|
  \le 2k^{12}
  \qquad\text{for every }u\in U.
\end{equation}
\end{lemma}

\begin{proof}
For $Z\subseteq U$ and $v\in Y\setminus B(Z)$, we can choose
$h$ colors from $C_Z(v)$ to form $S(v)$. By~\eqref{eq:available-colors},
this ensures that $c(u)\notin S(v)$ for every neighbor $u$ of $v$ in $Z$.
For $v\in B(Z)$, we have $|C_Z(v)|<h$ by~\eqref{eq:exception}.
We deal with these vertices in successive stages.

Choose a positive integer $m$ such that
\begin{equation}\label{eq:stage-limit}
  2^m>|Y|.
\end{equation}
For a sequence $Z_0,\ldots,Z_{m-1}$ of subsets of $U$,
define
\begin{equation}\label{eq:waiting}
  Y_0=Y,\qquad
  Y_{j+1}=Y_j\cap B(Z_j)
  \qquad(0\le j<m).
\end{equation}
For each $v\in Y_j\setminus Y_{j+1}$, we have
$v\notin B(Z_j)$ by~\eqref{eq:waiting} and hence
$|C_{Z_j}(v)|\ge h$ by~\eqref{eq:exception}.
Thus we can choose $S(v)$ from $C_{Z_j}(v)$ at stage $j$.

Put
\begin{equation}\label{eq:distance}
  \ell=2k^2.
\end{equation}
Then $2^\ell=2^{2k^2}=D^2$ by~\eqref{eq:degree}.

Our aim is to choose the sets $Z_0,\ldots,Z_{m-1}$ so that
$Y_m=\varnothing$ and, for each $u\in U$, the color $c(u)$
occurs in the sublists of at most $k^{10}$ neighbors of $u$
at any one stage and at no more than $\ell$ stages in total.
These two bounds suffice for~\eqref{eq:selection}, since
$\ell k^{10}=2k^{12}$.

For $0\le j<m$, let
\begin{equation}\label{eq:deletions}
  p_j=\sum_{v\in Y_j}|C(v)\setminus C_{Z_j}(v)|.
\end{equation}
Thus $p_j$ counts the pairs $(v,a)$ with $v\in Y_j$
and $a\in C(v)\setminus C_{Z_j}(v)$.

For $W\subseteq Y$, write
$N_H(W)=\bigcup_{v\in W}N_H(v)$.
For convenience, we set $Y_a=\varnothing$ for $a>m$,
so that $Y_{j+\ell}$ is defined for every $0\le j<m$.

We call a sequence $Z_0,\ldots,Z_{m-1}$ \emph{admissible}
if
\begin{equation}\label{eq:allowance}
  |Z_j\setminus N_H(Y_{j+\ell})|
  \le\frac{p_j}{k^{10}}
  \qquad(0\le j<m).
\end{equation}

The sequence with $Z_j=\varnothing$ for every $0\le j<m$
is admissible. Indeed, $C_{\varnothing}(v)=C(v)$ for
every $v\in Y$, so $p_j=0$ by~\eqref{eq:deletions},
and both sides of~\eqref{eq:allowance} are zero.

\begin{claim}\label{clm:empty}
For every admissible sequence $Z_0,\ldots,Z_{m-1}$,
we have $Y_m=\varnothing$.
\end{claim}

\begin{proof}
Fix an admissible sequence $Z_0,\ldots,Z_{m-1}$
and an index $0\le j<m$.
Since each list $C(v)$ has size $P$, we have
$p_j\le P|Y_j|$ by~\eqref{eq:deletions}.
Moreover, every vertex of $Y_{j+\ell}$ has at most $D$
neighbors in $H$ by~\eqref{eq:degree}. Hence
\[
  |N_H(Y_{j+\ell})|
  \le\sum_{v\in Y_{j+\ell}}d_H(v)
  \le D|Y_{j+\ell}|.
\]
By admissibility,
\[
  |Z_j|
  =|Z_j\setminus N_H(Y_{j+\ell})|
  +|Z_j\cap N_H(Y_{j+\ell})|
  \overset{\eqref{eq:allowance}}{\le}
  \frac{p_j}{k^{10}}+|N_H(Y_{j+\ell})|
  \le\frac{P|Y_j|}{k^{10}}+D|Y_{j+\ell}|.
\]

Since $Z_j\subseteq U$, we can apply
\eqref{eq:exception-bound} to $Z_j$.
Together with the preceding estimate, this gives
\begin{equation}\label{eq:shrink}
  |Y_{j+1}|
  \overset{\eqref{eq:waiting}}{\le}|B(Z_j)|
  \overset{\eqref{eq:exception-bound}}{\le}k^4|Z_j|
  \le k^4\left(\frac{P|Y_j|}{k^{10}}
  +D|Y_{j+\ell}|\right)
  \overset{\eqref{eq:list-sizes}}{=}
  \frac{|Y_j|}{k}+k^4D|Y_{j+\ell}|.
\end{equation}

To bound all the sets $Y_j$ simultaneously, let
\begin{equation}\label{eq:weighted-maximum}
  M=\max_{0\le a\le m}2^a|Y_a|.
\end{equation}
Since $Y_a=\varnothing$ for $a>m$, we have
$2^a|Y_a|\le M$ for every $a\ge0$.
Multiplying~\eqref{eq:shrink} by $2^{j+1}$ gives
\[
  2^{j+1}|Y_{j+1}|
  \le\frac2k\,2^j|Y_j|
  +\frac{2k^4D}{2^\ell}\,
  2^{j+\ell}|Y_{j+\ell}|
  \le\left(\frac2k+\frac{2k^4D}{2^\ell}\right)M
  =\left(\frac2k+\frac{2k^4}{D}\right)M,
\]
where the last equality uses $2^\ell=D^2$ by
\eqref{eq:distance} and~\eqref{eq:degree}.
Since $k\ge21$, we have
\[
  D=2^{k^2}=(2^k)^k\ge k^k\ge4k^4.
\]
Consequently,
\[
  \frac2k+\frac{2k^4}{D}
  \le\frac2{21}+\frac12<1.
\]

If $M>0$, it follows that
$2^{j+1}|Y_{j+1}|<M$ for every $0\le j<m$.
Thus the maximum in~\eqref{eq:weighted-maximum}
is attained at index zero, giving $M=|Y_0|=|Y|$.
This equality also holds if $M=0$.
By~\eqref{eq:weighted-maximum} and~\eqref{eq:stage-limit},
\[
  |Y_m|\le2^{-m}M=2^{-m}|Y|<1.
\]
Since $|Y_m|$ is a nonnegative integer, we conclude that
$Y_m=\varnothing$.
\end{proof}

Among all admissible sequences, choose a sequence
$Z_0,\ldots,Z_{m-1}$ maximizing
\begin{equation}\label{eq:maximize}
  \sum_{j=0}^{m-1}|Z_j|.
\end{equation}
Such a sequence exists since there are only finitely many
sequences of subsets of $U$ and at least one is admissible.
We fix this sequence for the rest of the proof.

\begin{claim}\label{clm:stages}
For every $0\le j<m$ and every $u\in U\setminus Z_j$,
we have
\begin{equation}\label{eq:late}
  N_H(u)\cap Y_{j+\ell}=\varnothing
\end{equation}
and
\begin{equation}\label{eq:load}
  \bigl|\{v\in N_H(u)\cap Y_j:
          c(u)\in C_{Z_j}(v)\}\bigr|<k^{10}.
\end{equation}
\end{claim}

\begin{proof}
Fix $0\le j<m$ and $u\in U\setminus Z_j$.
Consider the modified sequence
\begin{equation}\label{eq:modified-sequence}
  Z'_a=
  \begin{cases}
    Z_j\cup\{u\},&a=j,\\
    Z_a,&a\ne j
  \end{cases}
  \qquad(0\le a<m).
\end{equation}
Since $u\notin Z_j$, we have
\[
  \sum_{a=0}^{m-1}|Z'_a|
  =\sum_{a=0}^{m-1}|Z_a|+1.
\]
By the maximality of the original sequence
in~\eqref{eq:maximize}, the modified sequence cannot
be admissible.

Corresponding to~\eqref{eq:waiting} and~\eqref{eq:deletions},
define
\begin{equation}\label{eq:modified-waiting}
  Y'_0=Y,\qquad
  Y'_{a+1}=Y'_a\cap B(Z'_a)
  \qquad(0\le a<m)
\end{equation}
and
\begin{equation}\label{eq:modified-deletions}
  p'_a=\sum_{v\in Y'_a}|C(v)\setminus C_{Z'_a}(v)|
  \qquad(0\le a<m).
\end{equation}
As before, put $Y'_a=\varnothing$ for $a>m$.

We first show that
\begin{equation}\label{eq:modified-allowance}
  |Z'_a\setminus N_H(Y'_{a+\ell})|
  \le\frac{p'_a}{k^{10}}
  \qquad(0\le a<m,\ a\ne j).
\end{equation}

To this end, we compare the sets $Y'_a$ and $Y_a$.

Since $Z'_a=Z_a$ for $a<j$ by~\eqref{eq:modified-sequence},
it follows from~\eqref{eq:waiting} and
\eqref{eq:modified-waiting} that $Y'_a=Y_a$
for $0\le a\le j$.
At index $j$, we have $Z_j\subseteq Z'_j$,
so~\eqref{eq:available-colors} gives
\[
  C_{Z'_j}(v)\subseteq C_{Z_j}(v)
  \qquad(v\in Y).
\]
Hence $B(Z_j)\subseteq B(Z'_j)$ by~\eqref{eq:exception}.
Since $Y'_j=Y_j$, we obtain
\[
  Y'_{j+1}
  \overset{\eqref{eq:modified-waiting}}{=}
  Y'_j\cap B(Z'_j)
  =Y_j\cap B(Z'_j)
  \supseteq Y_j\cap B(Z_j)
  \overset{\eqref{eq:waiting}}{=}Y_{j+1}.
\]

For $j<a<m$, suppose that $Y'_a\supseteq Y_a$.
Since $Z'_a=Z_a$ by~\eqref{eq:modified-sequence},
we have
\[
  Y'_{a+1}
  \overset{\eqref{eq:modified-waiting}}{=}
  Y'_a\cap B(Z'_a)
  =Y'_a\cap B(Z_a)
  \supseteq Y_a\cap B(Z_a)
  \overset{\eqref{eq:waiting}}{=}Y_{a+1}.
\]
Thus $Y'_a\supseteq Y_a$ for $j<a\le m$ by induction.
Since $Y'_a=Y_a=\varnothing$ for $a>m$, we conclude that
\begin{equation}\label{eq:modified-sets}
  Y'_a=Y_a\quad(0\le a\le j),
  \qquad
  Y'_a\supseteq Y_a\quad(a>j).
\end{equation}

Fix $0\le a<m$ with $a\ne j$.
By~\eqref{eq:modified-sequence}, we have $Z'_a=Z_a$.
Since $Y'_a\supseteq Y_a$ by~\eqref{eq:modified-sets}
and all summands are nonnegative, we obtain
\[
  p'_a
  \overset{\eqref{eq:modified-deletions}}{=}
  \sum_{v\in Y'_a}|C(v)\setminus C_{Z'_a}(v)|
  =\sum_{v\in Y'_a}|C(v)\setminus C_{Z_a}(v)|
  \ge\sum_{v\in Y_a}|C(v)\setminus C_{Z_a}(v)|
  \overset{\eqref{eq:deletions}}{=}p_a.
\]
Moreover, $Y'_{a+\ell}\supseteq Y_{a+\ell}$
by~\eqref{eq:modified-sets}, so
\[
  N_H(Y'_{a+\ell})\supseteq N_H(Y_{a+\ell}).
\]
Since $Z'_a=Z_a$, it follows that
\[
  |Z'_a\setminus N_H(Y'_{a+\ell})|
  \le |Z_a\setminus N_H(Y_{a+\ell})|
  \overset{\eqref{eq:allowance}}{\le}
  \frac{p_a}{k^{10}}
  \le\frac{p'_a}{k^{10}}.
\]
This proves~\eqref{eq:modified-allowance}.

Since the modified sequence is not admissible,
the defining inequality for admissibility must fail
at some index. By~\eqref{eq:modified-allowance},
the only possible index is $j$. Hence
\begin{equation}\label{eq:failed-allowance}
  |Z'_j\setminus N_H(Y'_{j+\ell})|
  >\frac{p'_j}{k^{10}}.
\end{equation}

We now determine the change in $p_j$.
Since $Y'_j=Y_j$ by~\eqref{eq:modified-sets},
it follows from~\eqref{eq:deletions} and
\eqref{eq:modified-deletions} that
\[
  p'_j-p_j
  =\sum_{v\in Y_j}
    \bigl(|C(v)\setminus C_{Z'_j}(v)|
          -|C(v)\setminus C_{Z_j}(v)|\bigr).
\]
By~\eqref{eq:available-colors} and
\eqref{eq:modified-sequence}, we have
\[
  C_{Z'_j}(v)=
  \begin{cases}
    C_{Z_j}(v)\setminus\{c(u)\},&v\in N_H(u),\\
    C_{Z_j}(v),&v\notin N_H(u).
  \end{cases}
\]
Consequently,
\begin{equation}\label{eq:additional-deletions}
  p'_j-p_j
  =\bigl|\{v\in N_H(u)\cap Y_j:
           c(u)\in C_{Z_j}(v)\}\bigr|.
\end{equation}
In particular, $p'_j\ge p_j$.

Suppose that $u$ has a neighbor in $Y_{j+\ell}$.
Then
\[
  u\in N_H(Y_{j+\ell})
  \subseteq N_H(Y'_{j+\ell})
\]
by~\eqref{eq:modified-sets}.
Since $Z'_j=Z_j\cup\{u\}$, we have
\[
  Z'_j\setminus N_H(Y'_{j+\ell})
  \subseteq Z_j\setminus N_H(Y_{j+\ell}).
\]
It follows that
\[
  |Z'_j\setminus N_H(Y'_{j+\ell})|
  \le |Z_j\setminus N_H(Y_{j+\ell})|
  \overset{\eqref{eq:allowance}}{\le}
  \frac{p_j}{k^{10}}
  \le\frac{p'_j}{k^{10}},
\]
contradicting~\eqref{eq:failed-allowance}.
This proves~\eqref{eq:late}.

Finally, since $Z'_j=Z_j\cup\{u\}$ and
$N_H(Y'_{j+\ell})\supseteq N_H(Y_{j+\ell})$, we have
\[
  Z'_j\setminus N_H(Y'_{j+\ell})
  \subseteq
  \bigl(Z_j\setminus N_H(Y_{j+\ell})\bigr)\cup\{u\}.
\]
Consequently,
\[
  \frac{p'_j}{k^{10}}
  \overset{\eqref{eq:failed-allowance}}{<}
  |Z'_j\setminus N_H(Y'_{j+\ell})|
  \le |Z_j\setminus N_H(Y_{j+\ell})|+1
  \overset{\eqref{eq:allowance}}{\le}
  \frac{p_j}{k^{10}}+1.
\]
It follows that $p'_j-p_j<k^{10}$.
Together with~\eqref{eq:additional-deletions},
this proves~\eqref{eq:load}.
\end{proof}

We now return to the admissible sequence $Z_0,\ldots,Z_{m-1}$
chosen to maximize~\eqref{eq:maximize}.
By Claim~\ref{clm:empty}, we have $Y_m=\varnothing$.
Together with~\eqref{eq:waiting}, this gives
\[
  Y=Y_0\supseteq Y_1\supseteq\cdots
  \supseteq Y_m=\varnothing.
\]
Thus the sets $Y_j\setminus Y_{j+1}$ for $0\le j<m$
form a partition of $Y$.

For each $v\in Y_j\setminus Y_{j+1}$, we have
$v\notin B(Z_j)$ by~\eqref{eq:waiting}.
Hence $|C_{Z_j}(v)|\ge h$ by~\eqref{eq:exception},
and we choose any $h$ colors from $C_{Z_j}(v)$ to form
$S(v)$.

It remains to verify~\eqref{eq:selection}.
Fix $u\in U$ and, for $0\le j<m$, let
\begin{equation}\label{eq:stage-neighbors}
  Q_j(u)=\{v\in N_H(u)\cap(Y_j\setminus Y_{j+1}):
              c(u)\in S(v)\}.
\end{equation}
We first bound $|Q_j(u)|$ for each $j$.
If $u\in Z_j$, then $c(u)\notin C_{Z_j}(v)$ for every
neighbor $v$ of $u$ by~\eqref{eq:available-colors}.
Since $S(v)\subseteq C_{Z_j}(v)$ for every
$v\in Y_j\setminus Y_{j+1}$, we have $Q_j(u)=\varnothing$.

If $u\notin Z_j$, then
\[
  Q_j(u)\subseteq
  \{v\in N_H(u)\cap Y_j:c(u)\in C_{Z_j}(v)\}.
\]
By~\eqref{eq:load} of Claim~\ref{clm:stages}, the set
on the right has fewer than $k^{10}$ vertices.
Thus in both cases,
\begin{equation}\label{eq:stage-count}
  |Q_j(u)|<k^{10}\qquad(0\le j<m).
\end{equation}

We next bound the number of indices $j$ for which
$Q_j(u)\ne\varnothing$.
If every $Q_j(u)$ is empty, then~\eqref{eq:selection}
holds for $u$. Otherwise, let $i$ be the smallest index
for which $Q_i(u)\ne\varnothing$.
As shown above, this implies $u\notin Z_i$.
Applying~\eqref{eq:late} of Claim~\ref{clm:stages}
with $j=i$, we obtain
\[
  N_H(u)\cap Y_{i+\ell}=\varnothing.
\]
For every $j$ with $i+\ell\le j<m$, the inclusion
$Y_j\subseteq Y_{i+\ell}$ gives
\[
  Q_j(u)\subseteq N_H(u)\cap Y_j
  \subseteq N_H(u)\cap Y_{i+\ell}
  =\varnothing.
\]
By the choice of $i$, we also have $Q_j(u)=\varnothing$
for $j<i$. Thus $Q_j(u)\ne\varnothing$ requires
$i\le j<i+\ell$. Since $j<m$, only the indices
$i,\ldots,\min\{i+\ell-1,m-1\}$ can contribute.

Since the sets $Y_j\setminus Y_{j+1}$ form a partition
of $Y$, it follows from~\eqref{eq:stage-neighbors} that
the sets $Q_j(u)$ form a partition of
$\{v\in N_H(u):c(u)\in S(v)\}$, with empty parts permitted.
Therefore,
\[
  \bigl|\{v\in N_H(u):c(u)\in S(v)\}\bigr|
  =\sum_{j=0}^{m-1}|Q_j(u)|
  =\sum_{j=i}^{\min\{i+\ell-1,m-1\}}|Q_j(u)|
  \overset{\eqref{eq:stage-count}}{\le}\ell k^{10}
  \overset{\eqref{eq:distance}}{=}2k^{12}.
\]
This proves~\eqref{eq:selection}.
\end{proof}

\subsection{Disjoint sublists and the exchange lemma}

We now combine Lemmas~\ref{lem:degree},
\ref{lem:partition} and~\ref{lem:selection} to construct
the disjoint sublists needed for the exchange.

\begin{lemma}\label{lem:lists}
Let $k\ge21$ be an integer. Set
\begin{equation}\label{eq:sizes}
  A=k^{15},\qquad m=3k^{13}.
\end{equation}
Let $G$ be a $k$-choosable graph, let $X$ be an independent
set in $G$, and put $Y=V(G)\setminus X$.
For each $u\in X$, specify a color $c(u)$.
For each $v\in Y$, let $L(v)$ be a list of $A$ colors.

We can choose $m$ pairwise disjoint sublists
$L_1(v),\ldots,L_m(v)$ of $L(v)$, each of size $2k$,
at every vertex $v\in Y$ so that for every $u\in X$,
there exists an index $j=j(u)\in\{1,\ldots,m\}$ satisfying
\begin{equation}\label{eq:avoidance}
  c(u)\notin L_j(v)
  \qquad\text{for every }v\in N_G(u).
\end{equation}
\end{lemma}

\begin{proof}
Let $F$ be the spanning bipartite subgraph of $G$ consisting
of all edges between $X$ and $Y$.
Since $X$ is independent, $N_F(u)=N_G(u)$ for every $u\in X$.
As a subgraph of $G$, the graph $F$ is $k$-choosable.

Apply Lemma~\ref{lem:degree} to $F$ to obtain a partition
of $E(F)$ into $E_1$ and $E_2$.
Let $H$ be the spanning subgraph of $F$ with edge set $E_1$.
By Lemma~\ref{lem:degree}(\ref{item:incident}),
$\Delta(H)\le 2^{k^2}$.
Choose one endpoint of each edge in $E_2$ as in
Lemma~\ref{lem:degree}(\ref{item:endpoint}).

For each $uv\in E_2$ with $u\in X$ and $v\in Y$,
if $v$ is the chosen endpoint, delete $c(u)$ from $L(v)$
if present. Let $L'(v)$ be the remaining list at $v$.
Since each vertex is chosen for at most $k-1$ edges,
we have $|L'(v)|\ge A-(k-1)$.

Recall that $P=k^5$ and $h=k^3$ by~\eqref{eq:list-sizes}.
Fix a linear order on the set of colors
\begin{equation}\label{eq:color-universe}
  \mathcal C=
  \bigcup_{v\in Y}L'(v)\cup\{c(u):u\in X\}.
\end{equation}
Since $k\ge21$, it follows from~\eqref{eq:sizes} and~\eqref{eq:list-sizes} that
\[
  A-2km=k^{14}(k-6)\ge P+k.
\]
Thus $|L'(v)|\ge 2km-h+P$.
For each $v\in Y$, let $T(v)$ consist of the first
$2km-h$ colors of $L'(v)$ and let $C(v)$ consist of
the last $P$ colors. In particular,
\begin{equation}\label{eq:ordered-lists}
  |T(v)|=2km-h,\qquad |C(v)|=P,\qquad
  \max T(v)<\min C(v).
\end{equation}

Since $H$ is a $k$-choosable bipartite graph with
$\Delta(H)\le 2^{k^2}$, we can apply
Lemma~\ref{lem:partition} to $H$ with the specified
colors $c(u)$ and the lists $C(v)$.
This gives a partition $X=X_1\cup\cdots\cup X_k$
satisfying~\eqref{eq:parts}.
For each $i\in\{1,\ldots,k\}$, inequality~\eqref{eq:parts}
gives~\eqref{eq:exception-bound} with $U=X_i$.
By Lemma~\ref{lem:selection}, we can therefore choose
a sublist $S_i(v)\subseteq C(v)$ of size $h$ at each
$v\in Y$ such that
\[
  \bigl|\{v\in N_H(u):c(u)\in S_i(v)\}\bigr|
  \le 2k^{12}
  \qquad(u\in X_i).
\]

For each $uv\in E_2$ with $u\in X_i$ and $v\in Y$,
if $v$ was the chosen endpoint, then
$c(u)\notin L'(v)$ and hence $c(u)\notin S_i(v)$.
Thus every edge $uv\in E_2$ with $c(u)\in S_i(v)$
has $u$ as its chosen endpoint.
There are at most $k-1$ such edges at $u$ by
Lemma~\ref{lem:degree}(\ref{item:endpoint}).
Combining this count with~\eqref{eq:selection} for $U=X_i$ gives
\begin{equation}\label{eq:group-selection}
  \bigl|\{v\in N_F(u):c(u)\in S_i(v)\}\bigr|
  \le 2k^{12}+k-1
  \qquad(u\in X_i).
\end{equation}

Partition $\{1,\ldots,m\}$ into $k$ sets $I_1,\ldots,I_k$
of equal size, so that
\begin{equation}\label{eq:index-class-size}
  |I_i|=m/k=3k^{12}\qquad(1\le i\le k).
\end{equation}
For each $v\in Y$, we call a family of pairwise disjoint
sublists $L_1(v),\ldots,L_m(v)$ of $L'(v)$
\emph{admissible} if
\begin{equation}\label{eq:admissible-lists}
  T(v)\subseteq\bigcup_{s=1}^m L_s(v),
  \qquad
  |L_s(v)|=2k,
  \qquad
  L_s(v)\subseteq T(v)\cup S_i(v)
  \quad(1\le i\le k,\ s\in I_i).
\end{equation}

We first show that a partial distribution of the colors
of $T(v)$ can always be completed to an admissible family.

\begin{claim}\label{clm:completion}
Fix $v\in Y$. Let $D_1,\ldots,D_m$ be pairwise disjoint
subsets of $T(v)$, each of size at most $2k$.
There exists an admissible family $L_1(v),\ldots,L_m(v)$
such that $D_s\subseteq L_s(v)$ for every $1\le s\le m$.
\end{claim}

\begin{proof}
Since $D_1,\ldots,D_m$ are pairwise disjoint subsets
of $T(v)$, the number of colors of $T(v)$ that have
not yet been assigned is
\[
  \left|T(v)\setminus\bigcup_{s=1}^m D_s\right|
  =|T(v)|-\sum_{s=1}^m|D_s|
  \overset{\eqref{eq:ordered-lists}}{=}
  2km-h-\sum_{s=1}^m|D_s|
  =\sum_{s=1}^m(2k-|D_s|)-h.
\]
Thus the number of vacant places exceeds the number
of unassigned colors by exactly $h$.
We can therefore add each unassigned color to a set
of size less than $2k$, leaving exactly $h$ vacant places.

Fill these $h$ places one at a time.
To fill a place in the $s$th set, let $i$ be the unique
index with $s\in I_i$ and choose a color of $S_i(v)$
that belongs to none of the $m$ sets.
Such a color exists because $S_i(v)$ is disjoint from
$T(v)$, has size $h$, and fewer than $h$ colors outside
$T(v)$ have been added so far.
The resulting sets form the required admissible family.
\end{proof}

For each $u\in X_i$, we say that $u$ is \emph{satisfied}
if there exists an index $s\in I_i$ such that
\begin{equation}\label{eq:satisfied}
  c(u)\notin L_s(v)
  \qquad\text{for every }v\in N_F(u).
\end{equation}
Our goal is to choose an admissible family at each
$v\in Y$ so that every vertex of $X$ is satisfied.

Write the distinct colors in $\mathcal C$ from~\eqref{eq:color-universe}
as $a_1<\cdots<a_q$.
By Claim~\ref{clm:completion}, applied with all $D_s$
empty, admissible families exist at every vertex of $Y$.
Among all choices of an admissible family
$L_1(v),\ldots,L_m(v)$ at each $v\in Y$, choose one
that maximizes the integer $t\in\{0,\ldots,q\}$ for
which every $u\in X$ with $c(u)\in\{a_1,\ldots,a_t\}$
is satisfied.

Suppose that $t<q$ and put $a=a_{t+1}$.
Let
\begin{equation}\label{eq:participating-vertices}
  X(a)=\{u\in X:c(u)=a\},\qquad
  Y(a)=\{v\in Y:a\in T(v)\}.
\end{equation}
We will modify the sublists only at vertices of $Y(a)$
so that every vertex of $X(a)$ becomes satisfied,
while preserving the positions of all colors preceding $a$.

For each $v\in Y(a)$ and each $1\le s\le m$, put
\begin{equation}\label{eq:retained-colors}
  M_s(v)=\{b\in L_s(v):b<a\}.
\end{equation}
Since $a\in T(v)$, we have
\[
  a\le\max T(v)<\min C(v)
\]
by~\eqref{eq:ordered-lists}.
Thus no color of $M_s(v)$ belongs to $C(v)$.
Since $S_i(v)\subseteq C(v)$ for every $i$,
it follows from~\eqref{eq:admissible-lists} that
$M_s(v)\subseteq T(v)$.
Moreover, the sets $M_s(v)$ are pairwise disjoint
and none contains $a$. Hence
\begin{equation}\label{eq:retained-size}
  \sum_{s=1}^m|M_s(v)|
  \le |T(v)|-1
  \overset{\eqref{eq:ordered-lists}}{=}2km-h-1.
\end{equation}

\begin{claim}\label{clm:indices}
There exists a proper coloring
\[
  f:X(a)\cup Y(a)\longrightarrow\{1,\ldots,m\}
\]
of $F[X(a)\cup Y(a)]$ satisfying the following conditions.
\begin{enumerate}
\renewcommand{\labelenumi}{(\roman{enumi})}
\renewcommand{\theenumi}{\roman{enumi}}
\item\label{item:index-X}
For every $u\in X(a)\cap X_i$, we have $f(u)\in I_i$
and $a\notin L_{f(u)}(v)$ for every
$v\in N_F(u)\setminus Y(a)$.
\item\label{item:index-Y}
For every $v\in Y(a)$, we have $|M_{f(v)}(v)|<2k$.
\end{enumerate}
\end{claim}

\begin{proof}
For each $u\in X(a)\cap X_i$, define
\begin{equation}\label{eq:indices-X}
  J(u)=\{s\in I_i:a\notin L_s(v)
  \text{ for every }v\in N_F(u)\setminus Y(a)\}.
\end{equation}
For each $v\in Y(a)$, define
\begin{equation}\label{eq:indices-Y}
  J(v)=\{s\in\{1,\ldots,m\}:|M_s(v)|<2k\}.
\end{equation}
It suffices to show that $|J(w)|\ge k$ for every
$w\in X(a)\cup Y(a)$, since $F[X(a)\cup Y(a)]$
is $k$-choosable.

Fix $u\in X(a)\cap X_i$.
By~\eqref{eq:indices-X}, for each $s\in I_i\setminus J(u)$ there exists
a vertex $v\in N_F(u)\setminus Y(a)$ such that
$a\in L_s(v)$.
Since $v\notin Y(a)$, we have $a\notin T(v)$
by~\eqref{eq:participating-vertices}.
As $s\in I_i$, it follows from~\eqref{eq:admissible-lists}
that $a\in S_i(v)$.

Since the sublists at each $v$ are pairwise disjoint,
distinct indices in $I_i\setminus J(u)$ correspond
to distinct such neighbors of $u$.
Recalling that $a=c(u)$ since $u\in X(a)$, we obtain
\[
  |I_i\setminus J(u)|
  \le \bigl|\{v\in N_F(u):c(u)\in S_i(v)\}\bigr|
  \overset{\eqref{eq:group-selection}}{\le} 2k^{12}+k-1.
\]
Consequently,
\[
  |J(u)|\ge |I_i|-(2k^{12}+k-1)
  \overset{\eqref{eq:index-class-size}}{=}k^{12}-k+1\ge k.
\]

Now fix $v\in Y(a)$.
Since $M_s(v)\subseteq L_s(v)$ and $|L_s(v)|=2k$
by~\eqref{eq:retained-colors} and~\eqref{eq:admissible-lists},
equation~\eqref{eq:indices-Y} gives $|M_s(v)|=2k$
for every $s\in\{1,\ldots,m\}\setminus J(v)$.
Thus the terms with $s\notin J(v)$ contribute zero
to the sum of the numbers of vacant places. We obtain
\[
  2k|J(v)|
  =\sum_{s\in J(v)}2k
  \ge\sum_{s\in J(v)}(2k-|M_s(v)|)
  =\sum_{s=1}^m(2k-|M_s(v)|)
  =2km-\sum_{s=1}^m|M_s(v)|
  \overset{\eqref{eq:retained-size}}{\ge}h+1.
\]
Since $h=k^3$ by~\eqref{eq:list-sizes}, we have
\[
  |J(v)|\ge\frac{h+1}{2k}>\frac{k^2}{2}\ge k.
\]
This proves the claim.
\end{proof}

Fix a proper coloring $f$ as in Claim~\ref{clm:indices}.
For each $v\in Y(a)$ and each $1\le s\le m$, define
\begin{equation}\label{eq:prescribed-sets}
  M'_s(v)=
  \begin{cases}
    M_s(v)\cup\{a\}, & \text{if }s=f(v),\\
    M_s(v), & \text{if }s\ne f(v).
  \end{cases}
\end{equation}

Fix $v\in Y(a)$.
The sets $M_s(v)$ are pairwise disjoint subsets of
$T(v)\setminus\{a\}$. Since $a\in T(v)$ and we add $a$
to just one set, the sets $M'_s(v)$ are pairwise disjoint
subsets of $T(v)$.
By Claim~\ref{clm:indices}(\ref{item:index-Y}),
\[
  |M'_{f(v)}(v)|=|M_{f(v)}(v)|+1\le 2k.
\]
For $s\ne f(v)$, we have
$|M'_s(v)|=|M_s(v)|\le |L_s(v)|=2k$
by~\eqref{eq:prescribed-sets}, \eqref{eq:retained-colors}
and~\eqref{eq:admissible-lists}.
We may therefore apply Claim~\ref{clm:completion}
with $D_s=M'_s(v)$ for $1\le s\le m$.
This gives an admissible family
$\widehat L_1(v),\ldots,\widehat L_m(v)$ satisfying
\begin{equation}\label{eq:extended-sublists}
  M_s(v)\subseteq M'_s(v)\subseteq\widehat L_s(v)
  \qquad(1\le s\le m).
\end{equation}
Make this choice at each $v\in Y(a)$.
For every $v\in Y\setminus Y(a)$, set
$\widehat L_s(v)=L_s(v)$ for $1\le s\le m$.

We first verify that every vertex of $X(a)$ is satisfied.
Fix $u\in X(a)\cap X_i$ and consider the index
$f(u)\in I_i$ given by
Claim~\ref{clm:indices}(\ref{item:index-X}).

If $v\in N_F(u)\setminus Y(a)$, then
Claim~\ref{clm:indices}(\ref{item:index-X}) gives
\[
  a\notin L_{f(u)}(v)=\widehat L_{f(u)}(v).
\]
If $v\in N_F(u)\cap Y(a)$, then $uv$ is an edge of
$F[X(a)\cup Y(a)]$, so $f(u)\ne f(v)$.
By~\eqref{eq:prescribed-sets} and~\eqref{eq:extended-sublists},
\[
  a\in M'_{f(v)}(v)\subseteq\widehat L_{f(v)}(v).
\]
Since $\widehat L_{f(u)}(v)$ and $\widehat L_{f(v)}(v)$
are disjoint, we have $a\notin\widehat L_{f(u)}(v)$.
Thus $c(u)=a$ is absent from $\widehat L_{f(u)}(v)$
for every $v\in N_F(u)$, as required by~\eqref{eq:satisfied}.

We next show that for every $v\in Y(a)$ and every
$1\le s\le m$,
\begin{equation}\label{eq:retained-exactly}
  \{b\in\widehat L_s(v):b<a\}=M_s(v).
\end{equation}
Fix $v\in Y(a)$ and $s\in\{1,\ldots,m\}$.
By~\eqref{eq:retained-colors}, every color of $M_s(v)$
precedes $a$. Since $M_s(v)\subseteq\widehat L_s(v)$
by~\eqref{eq:extended-sublists}, we have
\[
  M_s(v)\subseteq\{b\in\widehat L_s(v):b<a\}.
\]

For the reverse inclusion, let $b\in\widehat L_s(v)$
with $b<a$.
By the admissibility of $\widehat L_1(v),\ldots,\widehat L_m(v)$
and~\eqref{eq:admissible-lists}, we have
$b\in T(v)\cup C(v)$, since $S_i(v)\subseteq C(v)$
for every $i$.
As $a\in T(v)$, we have
\[
  b<a\le\max T(v)<\min C(v)
\]
by~\eqref{eq:ordered-lists}.
Hence $b\in T(v)$.
Since $L_1(v),\ldots,L_m(v)$ form an admissible family,
we have
\[
  b\in T(v)\overset{\eqref{eq:admissible-lists}}{\subseteq}
  \bigcup_{r=1}^m L_r(v).
\]
Choose $r\in\{1,\ldots,m\}$ such that $b\in L_r(v)$.
Since $b<a$, we obtain
\[
  b\overset{\eqref{eq:retained-colors}}{\in}M_r(v)
  \overset{\eqref{eq:extended-sublists}}{\subseteq}
  \widehat L_r(v).
\]
Thus $b\in\widehat L_r(v)\cap\widehat L_s(v)$.
By admissibility, $\widehat L_r(v)$ and $\widehat L_s(v)$
are disjoint whenever $r\ne s$.
Consequently, $r=s$, and hence $b\in M_s(v)$ by~\eqref{eq:retained-colors}.
This proves the reverse inclusion.

Combining~\eqref{eq:retained-exactly}
with~\eqref{eq:retained-colors} and recalling that
$\widehat L_s(v)=L_s(v)$ for $v\in Y\setminus Y(a)$,
we obtain
\begin{equation}\label{eq:earlier-colors}
  \{b\in\widehat L_s(v):b<a\}
  =\{b\in L_s(v):b<a\}
  \qquad(v\in Y,\ 1\le s\le m).
\end{equation}

Now fix $u\in X_i$ with $c(u)<a$.
Since $a=a_{t+1}$, we have
$c(u)\in\{a_1,\ldots,a_t\}$.
By the choice of $t$, there exists an index $s\in I_i$
such that
\[
  c(u)\notin L_s(v)
  \qquad\text{for every }v\in N_F(u).
\]
Since $c(u)<a$, it follows from~\eqref{eq:earlier-colors}
that
\[
  c(u)\notin\widehat L_s(v)
  \qquad\text{for every }v\in N_F(u).
\]

Consequently, every $u\in X$ with $c(u)\le a$
is satisfied by the new admissible families.
Since $a=a_{t+1}$, this contradicts the maximality of $t$.

Thus $t=q$.
Since $c(u)\in\mathcal C=\{a_1,\ldots,a_q\}$
for every $u\in X$, the choice of $t$ implies that
every vertex of $X$ is satisfied.

For each $u\in X_i$, choose an index $j(u)\in I_i$
satisfying~\eqref{eq:satisfied}.
Since $N_F(u)=N_G(u)$, we have
\[
  c(u)\notin L_{j(u)}(v)
  \qquad\text{for every }v\in N_G(u).
\]
Moreover, by admissibility, the sublists
$L_1(v),\ldots,L_m(v)$ are pairwise disjoint and
each has size $2k$ at every $v\in Y$.
This proves the lemma.
\end{proof}

We now use Lemma~\ref{lem:lists} to prove the following
exchange lemma.

\begin{lemma}\label{lem:replacement}
Let $k\ge21$ be an integer. Let $G$ be a $k$-choosable graph.
Let $b$ and $n$ be integers satisfying $b\ge k-1$
and $n\ge k^{16}b$.
For each $v\in V(G)$, let $L(v)$ and $B(v)$ be disjoint
lists of sizes $n$ and $b$, respectively.

We can choose a sublist $R(v)\subseteq L(v)$ of size
$k-1$ at each vertex $v$ so that, for every choice of
a sublist $T(v)\subseteq B(v)$ of size $k-1$ at each
vertex $v$, the lists
\[
  \bigl(L(v)\setminus R(v)\bigr)\cup T(v),
  \qquad v\in V(G),
\]
admit a packing.
\end{lemma}

\begin{proof}
If $V(G)=\varnothing$, the conclusion is immediate.
Assume that $G$ is nonempty and put
\begin{equation}\label{eq:initial-columns}
  p=n-k+1.
\end{equation}
We first construct $p$ proper columns, leaving $k-1$ colors
of each list $L(v)$ unused.
For each vertex $v$ and each $a\in B(v)$, we designate
$k$ positions in row $v$ as candidates for inserting $a$.
To insert $a$, we move one of these $k$ entries to a new
column and put $a$ in its place.
Having $k$ choices in each row allows us to use
$k$-choosability to make the new column proper.

\begin{claim}\label{clm:candidate-columns}
There is an array $D=(D(v,\ell))$ with rows indexed by $V(G)$ and
columns indexed by $\{1,\ldots,p\}$ such that each column
is a proper coloring of $G$ and each row $v$ consists of
$p$ distinct colors of $L(v)$.
Moreover, we can choose a set $J(v,a)\subseteq\{1,\ldots,p\}$
of $k$ column indices for each $v\in V(G)$ and each $a\in B(v)$
so that the following conditions hold.
\begin{enumerate}
\renewcommand{\labelenumi}{(\roman{enumi})}
\renewcommand{\theenumi}{\roman{enumi}}
\item\label{item:neighbor-avoidance}
For every $v\in V(G)$, every $a\in B(v)$ and every
$\ell\in J(v,a)$, we have
\[
  D(w,\ell)\ne a
  \qquad\text{for every }w\in N_G(v).
\]
\item\label{item:same-vertex}
For every $v\in V(G)$ and all distinct $a,a'\in B(v)$,
we have $J(v,a)\cap J(v,a')=\varnothing$.
\item\label{item:adjacent-vertices}
For every $uv\in E(G)$, every $a\in B(u)$ and every
$a'\in B(v)$, we have $J(u,a)\cap J(v,a')=\varnothing$.
\end{enumerate}
\end{claim}

\begin{proof}
Give every vertex the same list of $k$ colors.
By $k$-choosability, $G$ admits a proper coloring from
these lists.
Let $X_1,\ldots,X_k$ be its color classes, some possibly empty.
For each $v\in V(G)$, order the colors of $B(v)$ as
$\beta_1(v),\ldots,\beta_b(v)$.

Let $A=k^{15}$ and $m=3k^{13}$ as in~\eqref{eq:sizes}.
Since $kbA=k^{16}b\le n$, at each vertex $v$ we can choose
$kb$ pairwise disjoint sublists of $L(v)$ of size $A$,
one for each pair $(i,j)$ with $1\le i\le k$ and $1\le j\le b$.
We construct a separate group of columns for each pair $(i,j)$
to provide candidate positions for $\beta_j(u)$ at every
$u\in X_i$.

Fix a pair $(i,j)$.
Apply Lemma~\ref{lem:lists} with $X=X_i$ and
$c(u)=\beta_j(u)$ for $u\in X_i$, using at each
$w\notin X_i$ the sublist reserved for $(i,j)$.
This gives $m$ pairwise disjoint sublists
$L_1^{i,j}(w),\ldots,L_m^{i,j}(w)$ of size $2k$
at each $w\notin X_i$.
By~\eqref{eq:avoidance}, for every $u\in X_i$ there
exists an index $s\in\{1,\ldots,m\}$ such that
\begin{equation}\label{eq:group-avoidance}
  \beta_j(u)\notin L_s^{i,j}(w)
  \qquad\text{for every }w\in N_G(u).
\end{equation}

Since $X_i$ is independent, every neighbor of a vertex
of $X_i$ lies outside $X_i$.
Thus~\eqref{eq:group-avoidance} imposes no restriction
on the sublists at vertices of $X_i$.
For each $w\in X_i$, choose $m$ pairwise disjoint
sublists $L_1^{i,j}(w),\ldots,L_m^{i,j}(w)$ of size
$2k$ from the sublist reserved for $(i,j)$.
This is possible since $2km\le A$ by~\eqref{eq:sizes}.

Fix $s\in\{1,\ldots,m\}$.
We construct $k$ columns of $D$ one at a time.
Each column will be a proper coloring of $G$, and
the $k$ entries in row $w$ will be distinct colors
of $L_s^{i,j}(w)$ for every $w\in V(G)$.

Suppose that we have constructed $t$ of these columns,
where $0\le t<k$.
For each $w\in V(G)$, let $L^*(w)$ consist of the
colors of $L_s^{i,j}(w)$ that have not been used in
row $w$ of these $t$ columns.
Since the $t$ entries in each row are distinct, we have
\[
  |L^*(w)|=2k-t\ge 2k-(k-1)=k+1
  \qquad\text{for every }w\in V(G).
\]
By $k$-choosability, there exists a proper coloring $f$
of $G$ such that $f(w)\in L^*(w)$ for every $w\in V(G)$.
Use $f$ as the next column of $D$, with $f(w)$ as
the entry in row $w$.
Repeating this procedure gives the required $k$ columns.

Carrying out this construction for each $s\in\{1,\ldots,m\}$
gives $km$ proper columns for the pair $(i,j)$.
Let $I_{i,j}$ be the set of indices of these $km$ columns.

Repeat this construction for all pairs $(i,j)$.
Since we construct a separate group of columns for each
pair, we have
\begin{equation}\label{eq:disjoint-column-groups}
  I_{i,j}\cap I_{i',j'}=\varnothing
  \qquad\text{whenever }(i,j)\ne(i',j').
\end{equation}
Moreover, the sublists $L_s^{i,j}(w)$ at each vertex $w$
are pairwise disjoint over all triples $(i,j,s)$.
Thus no color occurs twice in any row of $D$.

So far we have used exactly $k$ colors from each sublist
of size $2k$, leaving at least $k$ unused colors in each row.
We now allow any unused color of $L(v)$ in row $v$.
As long as at least $k$ colors remain in each row,
$k$-choosability gives another proper column.
Each column uses one color in each row, so all rows reach
$k-1$ unused colors simultaneously.
Thus $D$ has $n-(k-1)=p$ columns by~\eqref{eq:initial-columns}.

We now define the sets $J(v,a)$.
Fix $v\in V(G)$ and $a\in B(v)$.
Let $i$ be the unique index such that $v\in X_i$,
and let $j$ be the unique index such that $a=\beta_j(v)$.
By~\eqref{eq:group-avoidance}, there exists an index
$s\in\{1,\ldots,m\}$ such that
\[
  a\notin L_s^{i,j}(w)
  \qquad\text{for every }w\in N_G(v).
\]
Choose one such $s$ and let $J(v,a)$ be the set of
indices of the $k$ columns constructed using the
sublists $L_s^{i,j}(w)$, $w\in V(G)$.
By construction,
\begin{equation}\label{eq:candidate-group}
  |J(v,a)|=k
  \qquad\text{and}\qquad
  J(v,a)\subseteq I_{i,j}.
\end{equation}
For every $\ell\in J(v,a)$ and every $w\in N_G(v)$,
we have $D(w,\ell)\in L_s^{i,j}(w)$ and hence
$D(w,\ell)\ne a$.
This proves~(\ref{item:neighbor-avoidance}).

To prove~(\ref{item:same-vertex}), fix $v\in V(G)$
and distinct colors $a,a'\in B(v)$.
Let $i$ be the index such that $v\in X_i$, and write
\[
  a=\beta_j(v),\qquad a'=\beta_{j'}(v).
\]
Since $a\ne a'$, we have $j\ne j'$.
By~\eqref{eq:candidate-group},
\[
  J(v,a)\subseteq I_{i,j}
  \qquad\text{and}\qquad
  J(v,a')\subseteq I_{i,j'}.
\]
It follows that
\[
  J(v,a)\cap J(v,a')
  \subseteq I_{i,j}\cap I_{i,j'}
  \overset{\eqref{eq:disjoint-column-groups}}{=}\varnothing.
\]

Finally, to prove~(\ref{item:adjacent-vertices}),
fix $uv\in E(G)$, $a\in B(u)$ and $a'\in B(v)$.
Let $i$ and $i'$ be the indices such that
$u\in X_i$ and $v\in X_{i'}$, respectively.
Since $uv\in E(G)$ and each color class is independent,
we have $i\ne i'$.
Write
\[
  a=\beta_j(u),\qquad a'=\beta_{j'}(v).
\]
By~\eqref{eq:candidate-group},
\[
  J(u,a)\subseteq I_{i,j}
  \qquad\text{and}\qquad
  J(v,a')\subseteq I_{i',j'}.
\]
Since $i\ne i'$, we have $(i,j)\ne(i',j')$, regardless
of whether $j=j'$.
Consequently,
\[
  J(u,a)\cap J(v,a')
  \subseteq I_{i,j}\cap I_{i',j'}
  \overset{\eqref{eq:disjoint-column-groups}}{=}\varnothing.
\]
This proves the claim.
\end{proof}

Fix $D$ and the sets $J(v,a)$ given by
Claim~\ref{clm:candidate-columns}.
For each $v\in V(G)$, let
\begin{equation}\label{eq:removed-colors}
  R(v)=L(v)\setminus\{D(v,\ell):1\le\ell\le p\}.
\end{equation}
Since row $v$ contains $p$ distinct colors of $L(v)$,
we have $|R(v)|=n-p=k-1$ by~\eqref{eq:initial-columns}.

Now choose any $T(v)\subseteq B(v)$ of size $k-1$ at each
vertex $v$ and order its colors as $a_1(v),\ldots,a_{k-1}(v)$.
For each $r\in\{1,\ldots,k-1\}$, we choose the colors
for column $p+r$ from the unchanged array $D$.
For each $v\in V(G)$, since $a_r(v)\in T(v)\subseteq B(v)$,
the set $J(v,a_r(v))$ is defined and has size $k$
by Claim~\ref{clm:candidate-columns}.
Since the entries in row $v$ of $D$ are distinct, we have
\[
  \bigl|\{D(v,\ell):\ell\in J(v,a_r(v))\}\bigr|
  =|J(v,a_r(v))|=k.
\]
By $k$-choosability, these lists admit a proper coloring
$\varphi_r$ of $G$.
For each $v$, let $\ell_r(v)$ be the unique index such that
\begin{equation}\label{eq:exchange-position}
  \ell_r(v)\in J(v,a_r(v))
  \qquad\text{and}\qquad
  D(v,\ell_r(v))=\varphi_r(v).
\end{equation}

Fix $v\in V(G)$.
For any distinct $r,r'\in\{1,\ldots,k-1\}$, we have
$a_r(v)\ne a_{r'}(v)$.
By Claim~\ref{clm:candidate-columns}(\ref{item:same-vertex}),
\[
  J(v,a_r(v))\cap J(v,a_{r'}(v))=\varnothing.
\]
Since $\ell_r(v)\in J(v,a_r(v))$ and
$\ell_{r'}(v)\in J(v,a_{r'}(v))$
by~\eqref{eq:exchange-position}, we have
$\ell_r(v)\ne\ell_{r'}(v)$.
Thus the indices $\ell_1(v),\ldots,\ell_{k-1}(v)$
are pairwise distinct.

Form a new array by appending $k-1$ empty columns
to a copy of $D$.
Index these columns by $p+1,\ldots,p+k-1$.
For each $v\in V(G)$ and each $1\le r\le k-1$,
move the color $\varphi_r(v)$ from position
$(v,\ell_r(v))$ to position $(v,p+r)$ and put
$a_r(v)$ in the vacated position.

For each $v\in V(G)$, the $k-1$ positions
\[
  (v,\ell_1(v)),\ldots,(v,\ell_{k-1}(v))
\]
are pairwise distinct and lie in the first $p$ columns.
The colors in these positions are moved to
\[
  (v,p+1),\ldots,(v,p+k-1),
\]
respectively, one color to each new column.
Thus no two exchanges in row $v$ involve the same position.
Since exchanges at different vertices take place in
different rows, all exchanges can be performed simultaneously.

For each $1\le r\le k-1$, the entry in row $v$ of
column $p+r$ is $\varphi_r(v)$ for every $v\in V(G)$.
Since $\varphi_r$ is a proper coloring of $G$,
each of the last $k-1$ columns is proper.

We next verify that the first $p$ columns remain proper.
Fix $v\in V(G)$ and $r\in\{1,\ldots,k-1\}$.
The entry in position $(v,\ell_r(v))$ has been replaced
by $a_r(v)$.
Let $w\in N_G(v)$.
For every $1\le t\le k-1$, we have
$a_r(v)\in B(v)$ and $a_t(w)\in B(w)$.
Since $vw\in E(G)$,
Claim~\ref{clm:candidate-columns}(\ref{item:adjacent-vertices})
gives
\[
  J(v,a_r(v))\cap J(w,a_t(w))=\varnothing.
\]
It follows from~\eqref{eq:exchange-position} that
\[
  \ell_r(v)\ne\ell_t(w)
  \qquad\text{for every }1\le t\le k-1.
\]
Thus none of the exchanges in row $w$ changes the entry
in position $(w,\ell_r(v))$.
Since $\ell_r(v)\in J(v,a_r(v))$, we have
\[
  D(w,\ell_r(v))\ne a_r(v)
\]
by Claim~\ref{clm:candidate-columns}(\ref{item:neighbor-avoidance}).
Hence the new entry at $(v,\ell_r(v))$ differs from
the entry at every neighbor of $v$ in the same column.
Since the first $p$ columns were proper before the exchanges,
they remain proper.

Finally, fix $v\in V(G)$.
Since every entry in row $v$ of $D$ belongs to $L(v)$,
it follows from~\eqref{eq:removed-colors} that
\[
  L(v)\setminus R(v)
  =\{D(v,\ell):1\le\ell\le p\}.
\]
By Claim~\ref{clm:candidate-columns}, these $p$ colors
are pairwise distinct.

\begin{samepage}Let
\begin{equation}\label{eq:moved-indices}
  Q(v)=\{\ell_r(v):1\le r\le k-1\}.
\end{equation}
Since $\ell_1(v),\ldots,\ell_{k-1}(v)$ are pairwise
distinct indices in $\{1,\ldots,p\}$, we have
\[
  Q(v)\subseteq\{1,\ldots,p\}
  \qquad\text{and}\qquad
  |Q(v)|=k-1.
\]\end{samepage}

By~\eqref{eq:moved-indices}, for each $\ell\in Q(v)$ there is a unique
$r\in\{1,\ldots,k-1\}$ such that $\ell=\ell_r(v)$.
By~\eqref{eq:exchange-position}, the color
$D(v,\ell)=\varphi_r(v)$ has been moved from column
$\ell$ to column $p+r$ in row $v$.
For each $\ell\in\{1,\ldots,p\}\setminus Q(v)$,
the color $D(v,\ell)$ remains in column $\ell$.
Thus every color of $L(v)\setminus R(v)$ is retained
exactly once in row $v$.

The colors inserted into the positions indexed by $Q(v)$
are $a_1(v),\ldots,a_{k-1}(v)$, which are precisely
the distinct colors of $T(v)$.
Since $T(v)\subseteq B(v)$ and $B(v)\cap L(v)=\varnothing$,
we have
\[
  (L(v)\setminus R(v))\cap T(v)=\varnothing.
\]
Consequently, row $v$ contains every color of
\[
  \bigl(L(v)\setminus R(v)\bigr)\cup T(v)
\]
exactly once.
By~\eqref{eq:initial-columns}, there are $p+k-1=n$ columns.
Since each column is proper, the resulting
array is a packing of the required lists.
\end{proof}

\section{Proof of Theorem~\ref{thm:main}}\label{sec:main}

\begin{proof}
The assertion is immediate if $V(G)=\varnothing$.
We may therefore assume that $G$ is nonempty.
Put $K=\max\{k,21\}$, where $k=\ch(G)$.
By restricting each list of size $K$ to $k$ colors, we see
that $G$ is $K$-choosable.
Let $L_0$ be any $q$-list assignment of $G$ with $q\ge K^{33}$.

Put $d=K^{16}(K-1)$.
At each vertex $v$, partition $L_0(v)$ into $L(v)$ and $B(v)$
with $|B(v)|=d$.
Since $K-1\le d<K^{17}\le K^{32}$, we have
\[
  |L(v)|=q-d\ge K^{33}-K^{32}
  =K^{32}(K-1)=K^{16}|B(v)|.
\]
By Lemma~\ref{lem:replacement} with $K$ in place of $k$,
we can choose $R(v)\subseteq L(v)$ of size $K-1$ at each vertex
so that replacing $R(v)$ by any $K-1$ colors from $B(v)$
at each vertex gives a list assignment that admits a packing.

Since $R(v)\subseteq L(v)$, the lists $B(v)$ and $R(v)$
are disjoint. Moreover,
\[
  |B(v)|=K^{16}(K-1)=K^{16}|R(v)|.
\]
Applying Lemma~\ref{lem:replacement} again, this time removing
colors from $B(v)$ and taking replacements from $R(v)$,
we obtain $T(v)\subseteq B(v)$ of size $K-1$ at each vertex.
Since $|R(v)|=K-1$, the only possible replacement is $R(v)$
itself. Thus the lists
\begin{equation}\label{eq:exchanged-lists}
  B'(v)=\bigl(B(v)\setminus T(v)\bigr)\cup R(v)
  \qquad (v\in V(G))
\end{equation}
admit a packing.

Since $T(v)\subseteq B(v)$ and $|T(v)|=K-1$ at every vertex $v$,
the first application of Lemma~\ref{lem:replacement} guarantees
that the lists
\begin{equation}\label{eq:first-replacement}
  L'(v)=\bigl(L(v)\setminus R(v)\bigr)\cup T(v)
  \qquad (v\in V(G))
\end{equation}
also admit a packing.

\begin{samepage}By~\eqref{eq:first-replacement} and~\eqref{eq:exchanged-lists},
$L'(v)$ and $B'(v)$ partition $L_0(v)$ into lists of sizes
$q-d$ and $d$, respectively, as shown in Figure~\ref{fig:lists}.\end{samepage}
\begin{figure}[H]
\centering
\begin{tikzpicture}[x=1cm,y=1cm,inner sep=0pt]
  \node at (2.9,3.08) {$L(v)$};
  \node at (10.5,3.08) {$B(v)$};
  \fill[black!13] (4,1.95) rectangle (5.8,2.75)
                  (7.6,0) rectangle (9.4,0.8);
  \fill[black!30] (7.6,1.95) rectangle (9.4,2.75)
                  (4,0) rectangle (5.8,0.8);
  \foreach \offset in {0,1.95}{
    \begin{scope}[shift={(0,\offset)}]
      \draw (0,0) rectangle (5.8,0.8) (7.6,0) rectangle (13.4,0.8);
      \draw[black!55] (4,0)--(4,0.8) (9.4,0)--(9.4,0.8);
      \node at (2,0.4) {$L(v)\setminus R(v)$};
      \node at (11.4,0.4) {$B(v)\setminus T(v)$};
    \end{scope}
  }
  \node at (4.9,2.35) {$R(v)$};
  \node at (8.5,2.35) {$T(v)$};
  \node at (4.9,0.4) {$T(v)$};
  \node at (8.5,0.4) {$R(v)$};
  \draw[->,>=stealth,semithick]
    (4.9,1.95) .. controls (4.9,1.45) and (8.5,1.3) .. (8.5,0.8);
  \draw[->,>=stealth,semithick,preaction={draw=white,line width=3pt,-}]
    (8.5,1.95) .. controls (8.5,1.45) and (4.9,1.3) .. (4.9,0.8);
  \node at (2.9,-0.34) {$L'(v)$};
  \node at (10.5,-0.34) {$B'(v)$};
\end{tikzpicture}
\caption{The exchange of $R(v)$ and $T(v)$ at a vertex $v$.}
\label{fig:lists}
\end{figure}
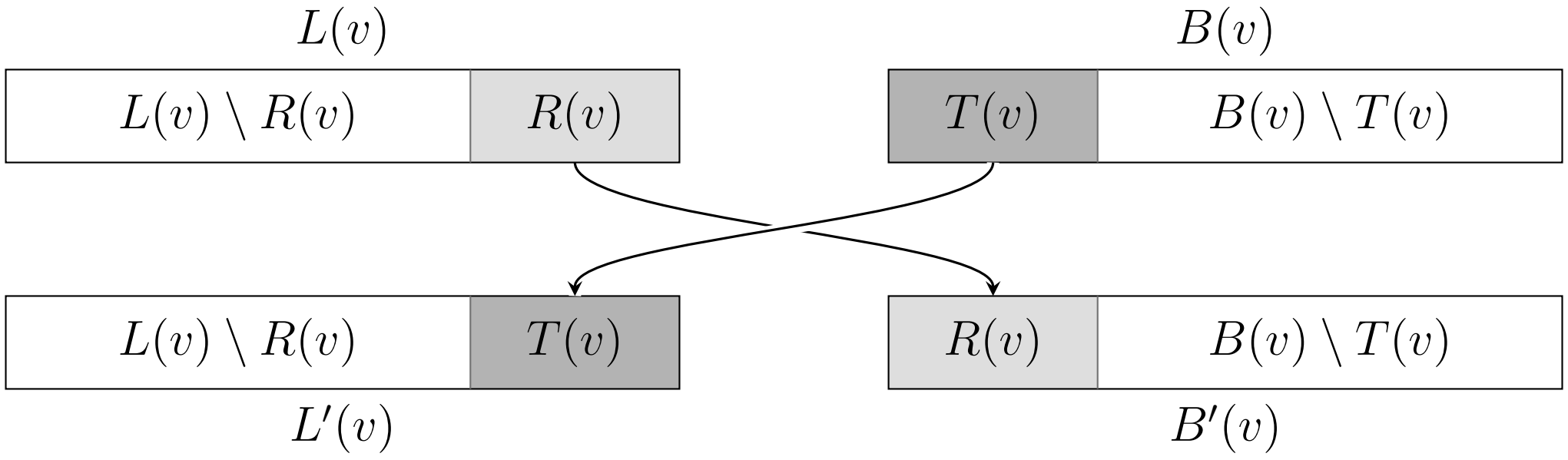

Placing the two packings side by side gives $q$ proper columns
in which each row $v$ contains every color of $L_0(v)$ exactly once.
Thus $L_0$ admits a packing. Taking $q=K^{33}$ gives
\[
  \pack(G)\le K^{33}=\max\{k,21\}^{33}.
  \qedhere
\]
\end{proof}

\section*{Declaration of AI assistance}

With constant input and direction from the author, GPT-6 Astra
(OpenAI) helped refine the mathematical arguments, check proofs,
and improve the exposition.
The author has independently verified all mathematical arguments
and takes full responsibility for the content of this paper.

\end{document}